\documentclass[11pt,a4paper]{article}
\usepackage[margin=27mm]{geometry}
\ifdefined\pdfgentounicode\input{glyphtounicode}\pdfgentounicode=1\fi
\usepackage[T1]{fontenc}
\usepackage{lmodern}
\usepackage{microtype}
\usepackage{amsmath,amssymb,amsthm}
\usepackage{enumitem}
\usepackage{needspace}
\usepackage[hidelinks]{hyperref}
\hypersetup{pdftitle={Cycle lengths in 2-connected graphs with equal independence number and radius}}

\numberwithin{equation}{section}

\newtheorem{theorem}{Theorem}
\newtheorem{lemma}{Lemma}[section]
\newtheorem{claim}{Claim}

\DeclareMathOperator{\rad}{rad}
\DeclareMathOperator{\ecc}{ecc}

\title{\vspace*{-20pt}\Large\bfseries Cycle lengths in $2$-connected graphs with equal independence number and radius}

\author{Ke Fan\qquad Xinyue Shao\thanks{Email: \texttt{51280155042@stu.ecnu.edu.cn}}\\[4pt]
  \small East China Normal University, Shanghai, China}

\date{\vspace{-6pt}\small December 2026}

\begin{document}
\maketitle
\vspace{-1.2em}

\begin{abstract}
We prove that if $G$ is a $2$-connected graph of order $n$ with independence number and radius both equal to $r$, then $G$ contains a cycle of every length from $2r+1$ to $n$. We prove that every connected claw-free, net-free graph $G$ with $\alpha(G)=\rad(G)\ge 3$ and no induced cycle of length at least five has a simplicial vertex. When $G$ is also $2$-connected, we use this vertex to obtain cycles of every length from $3$ to $|G|$.
\end{abstract}

\section{Introduction and preliminaries}\label{sec:preliminaries}
All graphs are finite, simple and undirected. We write $V(G)$ and $E(G)$ for the vertex and edge sets of $G$, and $|G|$ for its order. For $X\subseteq V(G)$, let $G[X]$ be the subgraph induced by $X$ and put $G-X=G[V(G)\setminus X]$. The independence number $\alpha(G)$ is the maximum size of a set of pairwise nonadjacent vertices. Two disjoint vertex sets are \emph{anticomplete} if no edge joins them.

For a connected graph $G$, let $d_G(u,v)$ denote the distance between $u$ and $v$. The eccentricity of $v$ and the radius of $G$ are given by
\[
 \ecc_G(v)=\max_{u\in V(G)}d_G(u,v),\qquad
 \rad(G)=\min_{v\in V(G)}\ecc_G(v).
\]
For $i\geq 1$, let $N_i(v)=\{u\in V(G):d_G(u,v)=i\}$. We write $N(v)=N_1(v)$ and $N[v]=N(v)\cup\{v\}$ for the open and closed neighborhoods of $v$, respectively. We include the subscript $G$ when needed. For an induced subgraph $H$ of $G$ and $x\in V(G)$, we use \hypertarget{def:nh}{$N_H(x)=N_G(x)\cap V(H)$}, even when $x\notin V(H)$.

A vertex $v$ is \emph{simplicial} if $N(v)$ is a clique. A graph $G$ is \emph{pancyclic} if it contains cycles of all lengths from $3$ to $|G|$, and \emph{locally connected} if $G[N(v)]$ is connected for every $v\in V(G)$. A graph of order $n\ge 3$ is \emph{vertex-pancyclic} if every vertex lies on a cycle of each integer length from $3$ to $n$. A set $X\subseteq V(G)$ \emph{dominates} $G$ if each vertex outside $X$ has a neighbor in $X$ and \emph{doubly dominates} $G$ if each has at least two. For a subgraph, we apply these terms to its vertex set. A \emph{claw} is $K_{1,3}$. A \emph{net} is obtained from a triangle with vertices $c_1,c_2,c_3$ by adding three leaves $l_1,l_2,l_3$, where $l_i$ is adjacent to $c_i$ for $1\le i\le 3$. A graph is \emph{claw-free} if it has no induced claw and \emph{CN-free} if it has neither an induced claw nor an induced net. The graph \hypertarget{def:s3}{$S_3^-$} is obtained from a chordless cycle $abcda$ by adding two nonadjacent vertices $x,y$ with neighborhoods $\{a,b\}$ and $\{b,c\}$, respectively. For integers $1\leq t\leq r$, an \hypertarget{def:ciliate}{\emph{$r$-ciliate}} with parameter $t$ is obtained by attaching a path of length $r-t$ at each vertex of $C_{2t}$ (a single edge when $t=1$), using distinct new vertices for all paths. This gives a path on $2r$ vertices when $t=1$ and $C_{2r}$ when $t=r\geq 2$.

It is well known that every connected graph $G$ satisfies
\[
 \alpha(G)\geq \rad(G).
\]
Graphs attaining equality have been studied in connection with Hamiltonian paths and cycles. DeLaVi\~na, Pepper and Waller~\cite{dpw} proved that every connected graph with equal independence number and radius has a Hamiltonian path. Recently, Zhan~\cite{Zhan} proved that under the same equality condition every $2$-connected graph is Hamiltonian and every $3$-connected graph is Hamiltonian-connected and pancyclic.

These results raise a natural question. Which cycle lengths are guaranteed if the graph is only $2$-connected? For each $r\geq 2$, the cycle $C_{2r+1}$ is $2$-connected and satisfies
\[
 \alpha(C_{2r+1})=\rad(C_{2r+1})=r,
\]
yet its only cycle has length $2r+1$. Thus pancyclicity need not hold. We show that every length from $2r+1$ to the order of the graph is guaranteed.

\begin{theorem}\label{thm:main}
Let $G$ be a $2$-connected graph of order $n$ with $\alpha(G)=\rad(G)=r$. Then $G$ contains a cycle of every integer length $\ell$ with $2r+1\leq\ell\leq n$.
\end{theorem}

The example of $C_{2r+1}$ shows that the lower bound $2r+1$ in Theorem~\ref{thm:main} is best possible for every $r\geq 2$.

\section{Graphs containing an induced net}

\begin{lemma}[Zhan {\cite[Corollary~7 and Theorem~3]{Zhan}}]\label{lem:zhan}
Every connected graph $G$ with $\alpha(G)=\rad(G)$ satisfies
\begin{equation}\label{eq:layers}
\alpha(G[N_i(v)])\le 2\qquad (v\in V(G),\ i=1,2),
\end{equation}
and is Hamiltonian if it is $2$-connected. In particular, every graph satisfying \eqref{eq:layers} is claw-free.
\end{lemma}

\begin{lemma}\label{lem:net}
Let $G$ be connected, satisfy \eqref{eq:layers}, and have radius at least three. If $G$ contains an induced net, then $G$ is locally connected.
\end{lemma}
\begin{proof}
Let $D$ be an induced net in $G$ with centers $c_1,c_2,c_3$ and corresponding leaves $l_1,l_2,l_3$. Throughout the proof, $i,j,k$ denote distinct elements of $\{1,2,3\}$, and $t$ ranges independently over this set. By~\eqref{eq:layers}, $G$ is claw-free.

We first classify the vertices $x$ outside $D$ with $\hyperlink{def:nh}{N_D(x)}\neq\varnothing$. No such vertex is adjacent to all three leaves, since otherwise $\{x,l_1,l_2,l_3\}$ would induce a claw centered at $x$. Suppose that $x$ is adjacent to $c_i$ but to none of the leaves. If $xc_j\notin E(G)$, then $\{c_i,x,l_i,c_j\}$ induces a claw centered at $c_i$. Thus $xc_j\in E(G)$ and, by symmetry, $xc_k\in E(G)$. Now $l_1,l_2,l_3$ form an independent set in $N_2(x)$, contrary to~\eqref{eq:layers}.

Suppose that $l_i$ is the only leaf adjacent to $x$. Then $xc_i\in E(G)$, since otherwise $x,l_j,l_k$ would form an independent set in $N_2(c_i)$. If $xc_j\in E(G)$, then $xc_k\in E(G)$ as well, for otherwise $\{c_j,x,c_k,l_j\}$ would induce a claw centered at $c_j$. Thus $N_G(x)\cap\{c_1,c_2,c_3\}$ is either $\{c_i\}$ or $\{c_1,c_2,c_3\}$. Hence $N_D(x)$ is one of the two sets
\[
 A_i=\{c_i,l_i\},\qquad B_i=\{c_1,c_2,c_3,l_i\}.
\]
Finally, if $x$ is adjacent to exactly two leaves, say $l_i$ and $l_j$, then $xc_k\notin E(G)$, since otherwise $\{x,l_i,l_j,c_k\}$ would induce a claw centered at $x$. Hence the neighbors of $x$ among the centers form a subset of $\{c_i,c_j\}$.

We claim that $V(D)$ dominates $G$. Otherwise, since $G$ is connected, there is a vertex $z$ at distance two from $V(D)$. Let $x$ be a neighbor of $z$ with a neighbor in $D$. If $xc_i\in E(G)$, then $z,l_j,l_k$ form an independent set in $N_2(c_i)$, contrary to~\eqref{eq:layers}. If $x$ has no neighbor among the centers, the preceding classification shows that $x$ is adjacent to exactly two leaves, say $l_i$ and $l_j$. Then $\{x,z,l_i,l_j\}$ induces a claw centered at $x$, again a contradiction.

Since $\ecc_G(c_i)\geq\rad(G)\geq 3$, for each $i$ we may choose a vertex $q_i$ with $d_G(c_i,q_i)\geq 3$. Every vertex of $D$ is within distance two of $c_i$, so $q_i\notin V(D)$. Moreover, $q_i$ is adjacent to none of $c_1,c_2,c_3,l_i$. By domination and the preceding classification, $N_D(q_i)=Q_i:=\{l_j,l_k\}$. The vertices $q_1,q_2,q_3$ are distinct because their neighborhoods in $D$ are distinct. We have $q_jq_k\in E(G)$, since otherwise $\{l_i,c_i,q_j,q_k\}$ would induce a claw centered at $l_i$. Hence $q_1,q_2,q_3$ form a triangle.

Suppose that $N_D(x)=\{c_i,l_i,l_j\}$ for some $x$ outside $D$. Since $xc_i\in E(G)$ and $d_G(c_i,q_i)\geq 3$, we have $xq_i\notin E(G)$. Then $\{l_j,x,c_j,q_i\}$ induces a claw centered at $l_j$, a contradiction. By symmetry, this excludes all cases in which $x$ is adjacent to exactly two leaves and exactly one center. Thus $N_D(x)$ is one of $A_i,B_i,Q_i,R_i$ for some $i$, where $R_i=\{c_j,c_k,l_j,l_k\}$. We say that $x$ is of type $T$ if $N_D(x)=T$.

Let $x$ be of type $A_i$. Then $xq_i\notin E(G)$, since otherwise $\{q_i,x,l_j,l_k\}$ would induce a claw. Also, $x$ is adjacent either to both $q_j$ and $q_k$ or to neither. Indeed, if $xq_j\in E(G)$ and $xq_k\notin E(G)$, then $\{q_j,x,l_k,q_k\}$ induces a claw, and the other case is symmetric. If both edges are absent, then $x,c_k,l_j$ form an independent set in $N_2(q_j)$, as witnessed by the paths $q_jl_ix$, $q_jl_kc_k$ and $q_jq_kl_j$, contrary to~\eqref{eq:layers}. Hence $x$ is adjacent to both $q_j$ and $q_k$.

Every vertex $x$ of type $Q_i$ other than $q_i$ is adjacent to each $q_t$. Indeed, $x$ and $q_t$ have a common neighbor among the leaves, say $l_s$, and neither is adjacent to $c_s$. If $xq_t\notin E(G)$, then $\{l_s,c_s,x,q_t\}$ induces a claw centered at $l_s$.

For each $i$, choose $r_i$ with $d_G(l_i,r_i)\geq 3$, which is possible since $\ecc_G(l_i)\geq\rad(G)\geq 3$. For distinct $i,j,k$, the paths $l_iq_kl_j$ and $l_iq_jq_i$ show that $l_j$ and $q_i$ are within distance two of $l_i$ in $G$. Hence every vertex of $D$ and each of $q_1,q_2,q_3$ is within distance two of $l_i$. For every $t\in\{1,2,3\}$, the same holds for every vertex of type $A_t$, $B_t$ or $Q_t$. Indeed, a vertex of type $A_t$ is adjacent to $l_i$ if $t=i$, and otherwise shares with $l_i$ a neighbor among $q_1,q_2,q_3$. A vertex of type $B_t$ is adjacent to $c_i$, and every additional vertex of type $Q_t$ is adjacent to all three of $q_1,q_2,q_3$. Moreover, every vertex of type $R_t$ with $t\neq i$ is adjacent to $l_i$. Thus $r_i$ must be of type $R_i$.

The vertices $r_1,r_2,r_3$ are distinct and pairwise nonadjacent, since $l_ir_j\in E(G)$ and $d_G(l_i,r_i)\geq 3$ for $j\neq i$. Likewise, $r_iq_j\notin E(G)$ for $j\neq i$, since $c_jr_i\in E(G)$ and $d_G(c_j,q_j)\geq 3$. Finally, $r_iq_i\in E(G)$, since otherwise $\{l_j,q_i,r_i,r_k\}$ would induce a claw centered at $l_j$.

Let $H$ be the subgraph induced by the twelve vertices $c_i,l_i,q_i,r_i$ $(1\leq i\leq 3)$. The $c$-vertices and the $q$-vertices each form a triangle. The edges $c_il_i$ and $q_ir_i$ are present for every $i$, and the remaining edges are $q_il_j,r_il_j,r_ic_j$ for $i\neq j$. Each open neighborhood in $H$ induces a five-cycle. For $c_i,l_i,q_i,r_i$, respectively, the cyclic orders are
\[
 (c_j,c_k,r_j,l_i,r_k),\quad (c_i,r_j,q_j,q_k,r_k),\quad
 (q_j,q_k,l_j,r_i,l_k),\quad (c_j,c_k,l_k,q_i,l_j).
\]
By construction, the two vertices in each of the six pairs $(c_i,q_i)$ and $(l_i,r_i)$ are at distance at least three in $G$. No vertex is adjacent to both members of any such pair.

We next show that for each $x\in V(G)\setminus V(H)$ there is a unique $h\in V(H)$ such that $N_G(x)\cap V(H)=N_H[h]$. We consider the four types in turn.

If $x$ is of type $A_i$, it is adjacent to $c_i,l_i,q_j,q_k$ but not to $q_i$. Since $d_G(l_i,r_i)\geq 3$, we have $xr_i\notin E(G)$. If $xr_j\notin E(G)$, then $\{c_i,x,r_j,c_j\}$ induces a claw. Hence $xr_j\in E(G)$ and, by symmetry, $xr_k\in E(G)$. Thus
\[
 N_G(x)\cap V(H)=\{c_i,l_i,q_j,q_k,r_j,r_k\}=N_H[l_i].
\]

If $x$ is of type $B_i$, the pairs $(c_t,q_t)$ exclude all edges $xq_t$, and the pair $(l_i,r_i)$ excludes $xr_i$. If $xr_j\notin E(G)$, then $\{c_k,x,r_i,r_j\}$ induces a claw. Thus $xr_j\in E(G)$ and, by symmetry, $xr_k\in E(G)$. It follows that
\[
 N_G(x)\cap V(H)=\{c_1,c_2,c_3,l_i,r_j,r_k\}=N_H[c_i].
\]

If $x$ is of type $Q_i$, it is adjacent to $l_j,l_k$ and all three of $q_1,q_2,q_3$. The pairs $(l_j,r_j)$ and $(l_k,r_k)$ exclude $xr_j$ and $xr_k$, respectively. We have $xr_i\in E(G)$, since otherwise $\{l_j,x,r_i,r_k\}$ would induce a claw. Hence
\[
 N_G(x)\cap V(H)=\{l_j,l_k,q_1,q_2,q_3,r_i\}=N_H[q_i].
\]

Finally, if $x$ is of type $R_i$, the distance conditions exclude $xq_j,xq_k,xr_j,xr_k$. If $xq_i\notin E(G)$, then $\{l_j,x,q_i,r_k\}$ induces a claw. If $xr_i\notin E(G)$, then $\{c_j,x,r_i,c_i\}$ induces a claw. Consequently,
\[
 N_G(x)\cap V(H)=\{c_j,c_k,l_j,l_k,q_i,r_i\}=N_H[r_i].
\]
In each case $h$ is unique, since $h$ is the only vertex of $H[N_H[h]]$ adjacent to all the others, the remaining five vertices inducing a five-cycle.

We now prove that $G$ is locally connected. First let $x\in V(G)\setminus V(H)$, and let $h$ be its corresponding vertex in $H$. The neighbors of $x$ in $H$ induce the connected graph $H[N_H[h]]$. For any $y\in N_G(x)\setminus V(H)$, let $h'$ be the corresponding vertex of $y$. Then $N_H[h]\cap N_H[h']\neq\varnothing$. Otherwise, for any two nonadjacent vertices $u,v$ of the five-cycle $H[N_H(h)]$, the set $\{x,y,u,v\}$ would induce a claw centered at $x$. Thus $y$ has a neighbor in $N_H[h]$, and $G[N_G(x)]$ is connected.

Next let $x\in V(H)$. Recall that $H[N_H(x)]$ is a five-cycle. For any $y\in N_G(x)\setminus V(H)$, let $h$ be its corresponding vertex in $H$. Then $x\in N_H[h]$. If $h\neq x$, then $h$ is a common neighbor of $x$ and $y$ in $H$. If $h=x$, then $y$ is adjacent to every vertex of $N_H(x)$. In either case, $y$ has a neighbor in $N_H(x)$. Thus $G[N_G(x)]$ is connected, completing the proof.
\end{proof}

\section{A simplicial vertex and cycle extension}

\begin{lemma}[Brandst\"adt and Dragan {\cite[Lemmas~2.1 and~2.2]{BD}}]\label{lem:bd}
In a connected CN-free graph, every induced cycle of length at least five, and every induced copy of \hyperlink{def:s3}{$S_3^-$}, doubly dominates the graph.
\end{lemma}

\begin{lemma}[Fajtlowicz {\cite[Theorem~2]{Fajtlowicz}}]\label{lem:fajtlowicz}
Every connected graph of radius $r\ge 1$ contains an induced \hyperlink{def:ciliate}{$r$-ciliate}, namely the bipartite graph of order $2t(r-t+1)$ obtained from a cycle $C_{2t}$ (understood as a single edge when $t=1$) by attaching a path of length $r-t$ to each cycle vertex using distinct new vertices, for some $1\le t\le r$.
\end{lemma}

\begin{lemma}\label{lem:simplicial}
Let $G$ be a connected CN-free graph with $\alpha(G) = \rad(G) = r \ge 3$. If $G$ contains no induced cycle of length at least five, then $G$ has a simplicial vertex.
\end{lemma}
\begin{proof}
We first show that $G$ contains no induced copy of $S_3^-$. Suppose to the contrary that $H \cong S_3^-$ is an induced subgraph of $G$. By the definition of $S_3^-$, there is a vertex $u \in V(H)$ adjacent to four of the other five vertices of $H$ and at distance two from the remaining one, so $V(H) \subseteq N[u] \cup N_2(u)$. By Lemma~\ref{lem:bd}, every vertex $v \notin V(H)$ has at least two neighbors in $H$. As $|V(H) \setminus N[u]| = 1$, at least one of these neighbors lies in $N[u]$. Consequently $\ecc_G(u) \le 2$, contradicting $\rad(G) = r \ge 3$.

By Lemma~\ref{lem:fajtlowicz}, since $\rad(G) = r$, the graph $G$ contains an induced $r$-ciliate for some $1 \le t \le r$. Let $X, Y$ be the partite sets of this induced $r$-ciliate. Both are independent in $G$, so
\[
2t(r - t + 1) = |X| + |Y| \le 2r,
\]
which gives $(t - 1)(r - t) \le 0$ directly. Since $1 \le t \le r$, we obtain $t = 1$ or $t = r$. The case $t = r$ yields an induced cycle of length $2r \ge 6$, contrary to hypothesis. Thus $t = 1$, and $G$ contains an induced path $P = p_1 p_2 \cdots p_{2r}$ of order $2r$. For each $x \notin V(P)$, set $A(x) = \{i : xp_i \in E(G)\}$. The two parity classes of $P$ are independent sets of size $r = \alpha(G)$ and hence dominate $G$; therefore $A(x)$ contains both an odd index and an even index, and in particular
\begin{equation}\label{eq:Asize}
|A(x)| \ge 2.
\end{equation}
Furthermore, for any two consecutive elements $i < j$ of $A(x)$,
\begin{equation}\label{eq:Agap}
j - i \le 2, \qquad \text{and } j - i = 2 \text{ implies } i = 1 \text{ or } j = 2r.
\end{equation}
Indeed, if $j - i \ge 3$, then $xp_i p_{i+1} \cdots p_j x$ is an induced cycle of length at least five, a contradiction. If $j = i + 2$ with $i > 1$ and $j < 2r$, then $xp_{i+1} \notin E(G)$; claw-freeness at $p_i$ and $p_{i+2}$ forces $xp_{i-1} \in E(G)$ and $xp_{i+3} \in E(G)$, respectively, so $\{x, p_{i-1}, p_i, p_{i+1}, p_{i+2}, p_{i+3}\}$ induces $S_3^-$ (with central four-cycle $xp_i p_{i+1} p_{i+2} x$), again a contradiction.

If $p_{2r}$ is simplicial, we are done. Assume instead that $p_{2r}$ is not simplicial, and note that $N(p_{2r}) \cap V(P) = \{p_{2r-1}\}$. If every vertex $x \in N(p_{2r}) \setminus V(P)$ satisfied $A(x) \subseteq \{2r-2, 2r-1, 2r\}$, then for each such $x$, its odd index must be $2r-1$, so $xp_{2r-1} \in E(G)$, and any two distinct vertices $x, x' \in N(p_{2r}) \setminus V(P)$ would be adjacent (otherwise $\{x, x', p_1, p_3, \dots, p_{2r-3}\}$ is an independent set of size $r + 1$). This would make $N(p_{2r})$ a clique, a contradiction. Hence there exists $y \in N(p_{2r}) \setminus V(P)$ adjacent to some path vertex of index at most $2r - 3$. We claim that $2r - 3 \in A(y)$: otherwise $A(y)$ contains consecutive elements $i < j$ of $A(y)$ with $i \le 2r - 4$ and $j \ge 2r - 2$, and \eqref{eq:Agap} forces $i = 2r - 4$ and $j = 2r - 2$, which is impossible since $r \ge 3$ implies $i > 1$ and $j < 2r$. Thus $yp_{2r-3}, yp_{2r} \in E(G)$. Following the path $p_r p_{r+1} \cdots p_{2r-3} y p_{2r}$ yields $d_G(p_r, p_{2r}) \le (r - 3) + 2 = r - 1$. Combining this with distances along $P$ gives
\begin{subequations}\label{eq:dist}
\begin{align}
d_G(p_r, p_i) &\le r - 1 && (1 \le i \le 2r), \label{eq:dist1} \\
d_G(p_r, p_i) &\le r - 2 && (2 \le i \le 2r - 2), \label{eq:dist2} \\
d_G(p_r, p_i) &\le r - 3 && (3 \le i \le 2r - 3). \label{eq:dist3}
\end{align}
\end{subequations}
All three bounds hold when $r = 3$. In \eqref{eq:dist3} the only index is then $i = 3$.

Since $\rad(G) = r$, there exists a vertex $z$ such that $d_G(p_r, z) \ge r$. Inequality \eqref{eq:dist1} implies $z \notin V(P)$, and \eqref{eq:dist2} implies $A(z) \subseteq \{1, 2r-1, 2r\}$. As $(2r - 1) - 1 = 2r - 2 \ge 4$, conditions \eqref{eq:Asize} and \eqref{eq:Agap} force
\begin{equation}\label{eq:Az}
A(z) = \{2r - 1, 2r\}.
\end{equation}
For any vertex $w \in N(z) \setminus V(P)$, inequality \eqref{eq:dist3} shows that $w$ has no neighbor in $\{p_3, \dots, p_{2r-3}\}$ (otherwise $d_G(p_r, z) \le (r - 3) + 2 = r - 1$), whence $A(w) \subseteq \{1, 2\} \cup \{2r-2, 2r-1, 2r\}$. Moreover, $A(w)$ cannot intersect both sets on the right-hand side: consecutive elements of $A(w)$ bridging them differ by at least $(2r - 2) - 2 = 2r - 4 \ge 2$, with equality only when $r = 3$ and the pair is $(2, 4)$, which violates \eqref{eq:Agap} because $2 > 1$ and $4 < 6 = 2r$. Furthermore, $A(w) \not\subseteq \{1, 2\}$, for otherwise \eqref{eq:Asize} yields $A(w) = \{1, 2\}$, and together with \eqref{eq:Az} the cycle $wp_2 p_3 \cdots p_{2r-1} z w$ would be an induced cycle of length $2r \ge 6$, a contradiction. Therefore $A(w) \subseteq \{2r-2, 2r-1, 2r\}$ for every $w \in N(z) \setminus V(P)$.

Let $I = \{p_1, p_3, \dots, p_{2r-3}\}$. Then $I$ is an independent set of size $r - 1$ that is anticomplete to $N(z)$: it sends no edges to any $w \in N(z) \setminus V(P)$ by the preceding inclusion, nor to $\{p_{2r-1}, p_{2r}\}$ by \eqref{eq:Az} and the fact that $P$ is induced. If $N(z)$ contained two nonadjacent vertices $u$ and $v$, then $I \cup \{u, v\}$ would be an independent set of size $r + 1$, contradicting $\alpha(G) = r$. Hence $N(z)$ is a clique, and $z$ is a simplicial vertex of $G$.
\end{proof}

\begin{lemma}[Duffus, Gould and Jacobson {\cite[Theorem~2]{DGJ}}]\label{lem:kelmans}
Every $2$-connected CN-free graph is Hamiltonian.
\end{lemma}

\Needspace{6\baselineskip}
\begin{lemma}\label{lem:extension}
Every $2$-connected CN-free graph having a simplicial vertex and no induced cycle of length at least five is pancyclic.
\end{lemma}
\begin{proof}
Let $J$ be such a graph and let $s$ be a simplicial vertex of $J$. Since $J$ is $2$-connected, $s$ has at least two neighbors; since $s$ is simplicial, its neighborhood induces a clique, so $s$ together with two of its neighbors forms a triangle $F_0$ with $|F_0| = 3$.

We first construct a nested sequence of $2$-connected induced subgraphs
\begin{equation}\label{eq:chain}
F_0 \subset F_1 \subset \cdots \subset F_m = J
\end{equation}
such that $|F_{i+1}| - |F_i| \in \{1, 2\}$ for every $0 \le i < m$.

Suppose that $F_i$ has been constructed and $F_i \ne J$. We consider two cases.

\medskip
\noindent\textbf{Case 1:} There exists a vertex $x \in V(J) \setminus V(F_i)$ having at least two neighbors in $F_i$.

Set $F_{i+1} = J[V(F_i) \cup \{x\}]$. Adding a vertex with at least two neighbors in a $2$-connected graph preserves $2$-connectivity, so $F_{i+1}$ is a $2$-connected induced subgraph with $|F_{i+1}| - |F_i| = 1$.

\medskip
\noindent\textbf{Case 2:} Every vertex in $V(J) \setminus V(F_i)$ has at most one neighbor in $F_i$.

Fix a component $C$ of $J - V(F_i)$. Among all paths $P = a x_1 \cdots x_t b$ with distinct $a, b \in V(F_i)$, $t \ge 1$, and $x_1, \dots, x_t \in V(C)$, choose one with $t$ minimum. Such a path exists because $C$ is connected and has two distinct neighbors in $F_i$. Case~2 gives $t \ge 2$. Furthermore, by the minimality of $t$ and the assumption of Case~2:
\begin{enumerate}[label=(\roman*), leftmargin=*, itemsep=2pt, topsep=4pt]
    \item\label{item:chord} $P$ has no chord, except possibly the edge $ab$;
    \item\label{item:ends} $x_1$ and $x_t$ have no neighbors in $F_i$ other than $a$ and $b$, respectively;
    \item\label{item:internal} no internal vertex $x_j$ ($1 < j < t$) has a neighbor in $F_i$.
\end{enumerate}
Indeed, for \ref{item:internal}, if $x_j c \in E(J)$ with $1 < j < t$ and $c \in V(F_i)$, choose $d \in \{a, b\} \setminus \{c\}$. The subpath from $d$ to $x_j$ followed by $x_j c$ has between $1$ and $t - 1$ internal vertices, all in $C$. This contradicts the minimality of $t$.

Let $Q$ be a shortest $a$-$b$ path in $F_i$ (in particular, if $ab \in E(J)$, then $Q$ is simply the edge $ab$). By \ref{item:chord}--\ref{item:internal}, $P \cup Q$ is an induced cycle in $J$ of length $|E(Q)| + t + 1 \ge t + 2$. Since $J$ contains no induced cycle of length at least five, we must have $t + 2 \le 4$, and hence $t = 2$. Setting $F_{i+1} = J[V(F_i) \cup \{x_1, x_2\}]$ attaches the ear $a x_1 x_2 b$ at two distinct vertices of $F_i$, so $F_{i+1}$ is a $2$-connected induced subgraph with $|F_{i+1}| - |F_i| = 2$.

\medskip
This process terminates in finitely many steps at $F_m = J$, yielding the desired sequence \eqref{eq:chain}. To handle the steps of size two, we establish the following claim.

\begin{claim}\label{clm:simplicial}
If $H$ is a $2$-connected graph of order at least $4$ and $s$ is a simplicial vertex of $H$, then $H - s$ is $2$-connected.
\end{claim}

\noindent\textit{Proof of Claim~\ref{clm:simplicial}.} Clearly $|H - s| = |H| - 1 \ge 3$. Let $v \in V(H - s)$ be arbitrary; we show that $(H - s) - v = (H - v) - s$ is connected. Since $H$ is $2$-connected, $H - v$ is connected. For any two vertices $u, w \in V(H) \setminus \{s, v\}$, let $R$ be a $u$-$w$ path in $H - v$. If $s \notin V(R)$, then $R$ lies in $(H - s) - v$. If $s \in V(R)$, let $s^-$ and $s^+$ denote the predecessor and successor of $s$ on $R$. Because $s$ is simplicial in $H$, we have $s^- s^+ \in E(H)$, so replacing the subpath $s^- s s^+$ with the edge $s^- s^+$ yields a $u$-$w$ path in $(H - s) - v$. Thus $(H - s) - v$ is connected for every $v \in V(H - s)$, and therefore $H - s$ is $2$-connected. \hfill $\diamond$

\medskip
We now complete the proof of the lemma. Each $F_i$ is a $2$-connected induced subgraph of $J$, and is therefore CN-free. By Lemma~\ref{lem:kelmans}, each $F_i$ contains a Hamilton cycle, which supplies a cycle of length $|F_i|$.

Whenever a step satisfies $|F_{i+1}| - |F_i| = 2$, the only skipped cycle length is $|F_{i+1}| - 1 = |F_i| + 1$. Note that $s \in V(F_0) \subseteq V(F_{i+1})$ remains simplicial in $F_{i+1}$, and $|F_{i+1}| = |F_i| + 2 \ge |F_0| + 2 = 5 \ge 4$. By Claim~\ref{clm:simplicial}, $F_{i+1} - s$ is $2$-connected. As an induced subgraph of $J$, $F_{i+1} - s$ is also CN-free, and hence Hamiltonian by Lemma~\ref{lem:kelmans}; its Hamilton cycle has length $|F_{i+1}| - 1$.

Consequently, $J$ contains cycles of all lengths from $3 = |F_0|$ to $|J| = |F_m|$, which proves that $J$ is pancyclic.
\end{proof}

\section{Proof of Theorem~\ref{thm:main}}

\begin{lemma}[Clark {\cite{Clark}}]\label{lem:clark}
Every connected, locally connected claw-free graph of order at least three is vertex-pancyclic; in particular, it is pancyclic.
\end{lemma}

\begin{lemma}[Zhan {\cite[Theorem~2.5]{Zhan2025}}]\label{lem:zhan2025}
Every $2$-connected graph of order at least seven in which every four vertices induce at least two edges is pancyclic.
\end{lemma}

\begin{proof}[Proof of Theorem~\ref{thm:main}]
Assume $n\ge2r+1$, as otherwise the assertion is vacuous. If $r=1$, $G$ is complete and the result follows. If $r=2$, any four vertices induce at least two edges, because a four-vertex graph with at most one edge has an independent triple. For $n\ge7$ apply Lemma~\ref{lem:zhan2025}. For $n=5,6$, Lemma~\ref{lem:zhan} supplies a Hamilton cycle. When $n=6$, write this cycle as $v_1v_2\cdots v_6v_1$. As $\alpha(G)=2$, the vertices $v_1,v_3,v_5$ cannot be independent; any edge among them is a chord that bypasses exactly one cycle vertex in one of the two directions, yielding a cycle of length five. This completes the case $r\le2$.

Assume $r\ge3$. By Lemma~\ref{lem:zhan}, $G$ satisfies \eqref{eq:layers} and is claw-free. If $G$ contains an induced net, Lemma~\ref{lem:net} gives local connectivity, so Lemma~\ref{lem:clark} gives pancyclicity. We may therefore assume $G$ is CN-free.

If $G$ contains an induced cycle $C$ of length $h\ge5$, then $\lfloor h/2\rfloor=\alpha(C)\le r$ and hence $h\le2r+1$. By Lemma~\ref{lem:bd}, each vertex outside $C$ has at least two neighbors on $C$. Enumerate those vertices as $x_1,\ldots,x_{n-h}$, and for $0\le j\le n-h$ let
\[
 G_j=G[V(C)\cup\{x_1,\ldots,x_j\}].
\]
Each $G_j$ is $2$-connected, by successively adjoining a vertex with at least two neighbors in the preceding subgraph. Each is also CN-free, being induced in $G$, and therefore Hamiltonian by Lemma~\ref{lem:kelmans}. Thus $G$ contains cycles of all lengths $h,h+1,\ldots,n$, including every required length.

Finally, suppose $G$ has no induced cycle of length at least five. By Lemma~\ref{lem:simplicial}, it contains a simplicial vertex. Lemma~\ref{lem:extension} now gives pancyclicity. In all cases $G$ contains a cycle of every integer length $\ell$ satisfying $2r+1\le\ell\le n$.
\end{proof}
\section*{Declarations}

\noindent\textbf{Use of generative AI.} During the preparation of this manuscript, the authors used \mbox{ChatGPT}~6 to assist with exploring proof strategies, verifying mathematical arguments, and refining the exposition and formatting. Following the use of this tool, the authors independently reviewed, verified, and edited all content and take full responsibility for the mathematical validity and integrity of the manuscript.

\smallskip
\noindent\textbf{Competing interests.} The authors declare that they have no competing financial or non-financial interests that are directly or indirectly related to the work reported in this manuscript.

\smallskip
\noindent\textbf{Data availability.} Data sharing is not applicable to this article, as no datasets were generated or analyzed during the current study.

\end{document}